\documentclass[12pt]{amsart}
\usepackage{amssymb}
\usepackage{amsmath}
\usepackage{amsthm}
\usepackage{changepage}
\usepackage{caption}
\usepackage{array}
\usepackage{enumitem}
\usepackage{graphicx}
\usepackage{xcolor}
\newtheorem{theorem}{Theorem}[section]
\newtheorem{lemma}[theorem]{Lemma}
\newtheorem{corollary}[theorem]{Corollary}
\newtheorem{proposition}[theorem]{Proposition}

\usepackage{subfig}
\usepackage{hyperref}
\usepackage{ulem}

\theoremstyle{definition}

\theoremstyle{remark}
\newtheorem{remark}[theorem]{Remark}
\newtheorem{claim}[theorem]{Claim}

\numberwithin{equation}{section}

\newcommand{\bbP}{\mathbb{P}}

\newcommand{\bbZ}{\mathbb{Z}}

\def\Gal{{\text{Gal}}}

\def\NS{{\rm{NS}}}

\def\I{{\text{I}}}
\def\II{{\text{II}}}
\def\III{{\text{III}}}
\def\IV{{\text{IV}}}

\newcommand{\F}{\mathbb{F}}
\newcommand{\Z}{\mathbb{Z}}

\newcommand{\PP}{\mathbb{P}}

\newcommand{\sz}{\sigma}

\begin{document}

\title{Zariski K3 surfaces with large Artin invariants}


\author{Shushi Harashita}
\address{Faculty of Environment and Information Sciences, Yokohama National University, 79-7 Tokiwadai, Hodogaya-ku,
Yokohama, Kanagawa, 240-8501, Japan}
\email{harashita-shushi-nr@ynu.ac.jp}

\author{Toshiyuki Katsura}
\address{Graduate School of Mathematical Sciences, The University of Tokyo, Tokyo,
153-8914, Japan}
\email{tkatsura@g.ecc.u-tokyo.ac.jp}

\author{Matthias Sch\"utt}
\address{Institut f\"ur Algebraische Geometrie, 
Leibniz Universit\"at Hannover, Welfengarten 1, 30167 Hannover, Germany}

\address{Riemann Center for Geometry and Physics, Leibniz University
  Hannover, Appelstrasse 2, 30167 Hannover, Germany}
\email{schuett@math.uni-hannover.de}

\thanks{The first author's research is supported by JSPS KAKENHI Grant Number 26K22250 Grant-in-Aid for Challenging Research (Exploratory). The research of the second author is partially supported by JSPS KAKENHI Grant-in-Aid 
for Scientific Research (C) No.26K06737. The third author's research is partly conducted in the framework of the research training
group GRK 2965: From Geometry to Numbers,
funded by DFG}

\date{\today}

\begin{abstract}
We show that any supersingular K3 surface in characteristic 3 with Artin invariant $\sigma = 7$
is a Zariski surface; in particular, it is unirational.
In addition, we 
provide examples of Zariski K3 surfaces with Artin invariants $3,5,6,8,9$
in certain congruence classes of characteristics
by employing that Kondo's K3 surfaces are dominated by special products of curves.
\end{abstract}

\maketitle

\markboth{Unirationality of K3 surfaces}{S. Harashita, T. Katsura and M. Sch\"utt}

\section{Introduction}

Unirational varieties are central objects in algebraic geometry.
In dimension one, they are automatically rational by L\"uroth's theorem
while in dimension 3 this need not be true as classically shown by the example of cubic threefolds
due to Clemens--Griffiths.
Dimension 2 forms an exceptional situation.
Indeed,
over the complex numbers unirational is equivalent to rational;
this can be regarded as a consequence of Castelnuovo's rationality criterion because 
any regular pluricanonical form pulls back non-trivially to the unirational cover (up to birationalities).
In contrast, positive characteristic warrants the last property void due to inseparability issues.
Hence the questions arises which non-rational surfaces are unirational.

The central test case consists in supersingular K3 surfaces
where a conjecture attributed 
to Artin and Shioda
states that any supersingular K3 surfaces ought to be unirational.
Until very recently, this was only solved completely
in characteristic $2$ by Rudakov--Shafarevich \cite{RS}
and, in odd characteristic,
for Kummer surfaces (Artin invariant $\sigma\leq 2$) by Shioda \cite{Shioda-unirat};
in addition, in characteristic 3 for Artin invariant $\sigma\leq 6$ by the existence of quasi-elliptic fibrations,
and in characteristic 5 for Artin invariant $\sigma\leq 3$ by Pho--Shimada \cite{Pho-Shimada}.

In odd characteristic, all of this is superseded by the unirationality result 
for Artin invariant $\sigma\leq 9$
announced in \cite{Zou}.
The aim of this note is to give an independent proof of the following result 
-- and a partial strengthening towards Zariski surfaces.
Recall that a surface is called Zariski if it admits a  purely inseparable cover of degree $p$ by $\bbP^2$.

\begin{theorem}
\label{thm}
Let $X$ be a supersingular K3 surface in characteristic 3 with Artin invariant $\sigma = 7$.
Then $X$ is unirational. More precisely, $X$ is a Zariski surface.
\end{theorem}

The proof is organized as follows:
we use that any supersingular K3 surface $X$ in characteristic 3 with Artin invariant $\sigma = 7$
admits a 3-divisible $A_2^{\oplus 6}$ configuration of smooth rational curves as 
in \cite{KS} (Section \ref{s:L}).
On the one hand, this gives rise to an inseparable degree three cover $\tilde X$ (Section \ref{s:3}),
on the other hand to a 3-torsion line bundle on the generic fibre of a suitable genus one fibration 
on $X$
which descends to a 3-torsion point on the relative Jacobian (Section \ref{s:Jac}).
In turn, this induces a quotient map to the Jacobian of $\tilde X$.
Finally, we prove that $J(\tilde X)$ is rational using work of 
Ito--Liedtke \cite{IL} (Proposition \ref{rational})
and infer the same property for $\tilde X$ to conclude the proof of Theorem \ref{thm}.


In Section~\ref{sec:kondo}, we show, among other things, 
that for many odd characteristics, including 3, the Artin invariant of a Zariski K3 surface can exceed 7 (in characteristic $2$
every supersingular K3 surface is a Zariski surface \cite{RS}). 
This is obtained from an exhaustive analysis of a subclass of the surfaces studied by Kondo in [10, \S 7]. For example,
 the K3 surfaces with
non-symplectic automorphisms of order $17$ and $19$ in [10, \S 7],
\[
S_{17}\colon\ y^2=x^3+t^7x+t^2,\qquad S_{19}\colon\ y^2=x^3+t^7x+t,
\]
are Zariski surfaces with $\sz=8$ if $p\equiv3,6\pmod{17}$, in
particular if $p=3$, and with $\sz=9$ if $p\equiv2,10\pmod{19}$,
respectively (Theorem~\ref{thm:kondo}). The Zariski property comes from a
purely inseparable map of degree $p$ from a rational quotient of a product
of curves, following \cite{KS}, and the Artin invariant is determined by
Nygaard's theorem on the action of automorphisms on the regular
$2$-form \cite{Ny}. The case $\sz=10$ remains open.

\section{Preliminaries}

In this section, we summarize the theory of conductors of elliptic curves,
which will be used in subsequent sections.

Let $k$ be an algebraically closed field of characteristic $p>0$, and
$K$ be a one-variable algebraic function field over $k$.
Let $E$ and $E'$ be elliptic curves defined over $K$, and let
$$
      \theta : E \longrightarrow E'
$$
be an isogeny defined over $K$. For any place $v$ of $K$, let $K_v$ denote 
the completion of $K$ at $v$, and let $G_{K_v} =\Gal(\overline{K_v}/K_v)$ be 
its absolute Galois group.
The following lemma is well known to specialists. However, we have been unable to find 
a suitable reference, we include a proof for completeness.
\begin{lemma}\label{conductor}
The conductor exponents of $E$ and $E'$ at $v$ are equal; that is, $f_v(E) = f_v(E')$.
\end{lemma}

\begin{proof}
Fix a prime $\ell \neq p$, and put
$$
 V_{\ell}(E) = T_{\ell}(E) \otimes_{{\mathbb Z}_{\ell}} {\mathbb Q}_{\ell}, \;\;\;
 V_{\ell}(E') = T_{\ell}(E') \otimes_{{\mathbb Z}_{\ell}} {\mathbb Q}_{\ell}.
$$
The isogeny $\theta$ induces a $G_K$-equivariant isomorphism
$$
       V_{\ell}(\theta) :  \;\; V_{\ell}(E)\cong  V_{\ell}(E').
$$
Indeed, there exist a positive integer $N$ and a dual isogeny $\theta': E' \longrightarrow E$
such that
$$
         \theta' \circ \theta = [N]_{E}, \;\;\; \theta \circ \theta' = [N]_{E'}.
$$
Therefore, $V_{\ell}(\theta') \circ V_{\ell}(\theta) = N\cdot {\rm id}_{V_{\ell}(E)}$.
Since $N \neq 0$, the homomorphism $V_{\ell}(\theta)$ is an isomorphism.

Since this isomorphism is $G_K$-equivariant, it induces an isomorphism of the corresponding local Galois representations at each place $v$: 
$$
         V_{\ell}(E)\vert_{G_{K_{v}}} \cong V_{\ell}(E')\vert_{G_{K_{v}}}.
$$
In particular, the actions of the inertia group $I_v$ and the wild inertia subgroup $P_v$ 
are identified under this isomorphism. It follows that 
$$
    \dim_{{\mathbb Q}_{\ell}}V_{\ell}(E)^{I_v} = \dim_{{\mathbb Q}_{\ell}}V_{\ell}(E')^{I_v},  \;\;\;
      \operatorname{Swan}_v(V_{\ell}(E)) = \operatorname{Swan}_v(V_{\ell}(E')).
$$
Since the conductor exponent is given by 
$$
f_v(E) = 2 - \dim_{{\mathbb Q}_{\ell}}V_{\ell}(E)^{I_v} + \operatorname{Swan}_v(V_{\ell}(E)),
$$
we conclude that $f_v(E)= f_v(E')$.
\end{proof}

The global conductor exponent $f(E)$ of $E$ is defined by 
$$
     f(E) = \sum_{v}f_v(E).
$$
Therefore, we have the following:
\begin{lemma}
When the elliptic curve $E$ is isogenous to the elliptic curve $E'$ over $K$, then $f(E) =f(E')$.
\end{lemma}

We denote by $\Delta_{min}$ the minimal discriminant of $E$, and by $m_v$ 
the number of irreducible
components of the special fiber of the N\'eron model of $E$ at $v$. 
Then, we have Ogg's formula:
$$
     f_v(E) = {\rm ord}_v(\Delta_{min}) + 1 -m_v.
$$

\section{An invertible sheaf of order 3}
\label{s:L}

Let $k$ be an algebraically closed field of characteristic 3, and $X$ be a supersingular 
K3 surface defined over $k$ with the Artin invariant $\sigma = 7$;
that is, 
 the N\'eron-Severi lattice ${\rm NS}(X)$  of $X$ has discriminant group
 \[
 {\NS}(X)^\vee/\NS(X) \cong (\bbZ/p\bbZ)^{2\sigma}.
 \]
Then, we have
\begin{eqnarray}
\label{eq:NS}
    {\rm NS}(X) \cong U(3) \oplus \bar{L} \oplus E_8(3)
\end{eqnarray}
by Rudakov-Shafarevich \cite{RS1}.
Here, $L = A_{2}^{\oplus 6}$ and $\bar{L}$ is an overlattice lattice of index $3$
with root-sublattice $R(\bar L) = A_2^{\oplus 6}$.
We denote by $U$ the hyperbolic lattice and by $E_8$ the root lattice 
associated with the Dynkin diagram of type $E_8$,
with brackets indicating scaling the intersection form.

Let $F$ be a primitive isotropic element of $U(3)$, that is, an element satisfying $F^2 = 0$. 
Up to changing the sign, we may assume by Riemann--Roch that $F$ is effective.
After applying a suitable reflexion,
we may thus assume that $F$ defines a genus-one fibration 
$$\varphi : X \longrightarrow {\mathbf P}^1.
$$
Since the characteristic is $3$ and the Artin invariant is $7$, 
$X$ has no quasi-elliptic fibration. Therefore,
this fibration is necessarily elliptic. 
(Alternatively, this can be read off from the orthogonal summands $\bar{L} \oplus E_8(3)$ in \eqref{eq:NS}
since their root-sublattice has rank 12, cf.\ \cite[\S 4]{RS1} or \cite[Thm.\ 7]{ES}.)
Moreover,
we may assume that $F$ is represented by an irreducible elliptic curve.
We may also assume that each $A_2$-lattice is represented by a pair of 
irreducible curves $C_i$
and $C'_i$ satisfying $C_i^2 = {C'_i}^2 = -2$ and $C_i\cdot C'_i  = 1$ for $i = 1, 2, \ldots, 6$.
By construction, each pair $C_i$, $C'_i$ is orthogonal to $F$ and thus contained in a fiber. 
The fibre types can be determined, up to a little ambiguity, by \eqref{eq:NS} because, as before, 
$$
F^\perp/\bbZ F \cong  \bar{L} \oplus E_8(3)
$$
has root-sublattice $A_2^{\otimes 6}$.
Hence each $A_2$-summand gives rise 
to a singular fiber of type ${\rm I}_3$
or ${\rm IV}$, with two of the three fibre components given by $C_i, C_i'$ for some $i$. The remaining singular fibers must consist of a single irreducible
component and are therefore of type ${\rm I}_1$ or ${\rm II}$ (the latter, just like type ${\rm IV}$, 
coming with wild ramification 
measured by the Swan conductor as we shall exploit below).

Since $\bar{L}$ is an overlattice lattice of $L$ of index $3$, there exists 
an element $D \in \bar{L} \setminus L$ such that 
$3D = \sum_{i=1}^{6} (\alpha_i C_i + \beta_{i}C'_i)$, 
where $\alpha_i, \beta_i \in {\mathbb Z}$ 
for $i = 1,2, \ldots, 6$. By choosing sutable integers $a_i, b_i, c_i, d_i$
such that $0 \leq a_i, b_i \leq 2$ and $(a_i, b_i)\neq (0, 0)$,
we can write
$$
 3D = \sum_{i=1}^{6} (\alpha_i C_i + \beta_{i}C'_i) 
 = 3\sum_{i=1}^{6} (c_i C_i + d_{i}C'_i) + \sum_{i=1}^{6} (a_i C_i + b_{i}C'_i).
$$
It follows that $\sum_{i=1}^{6} (a_i C_i + b_{i}C'_i)$ is divisible by $3$ 
in ${\rm NS}(X)$.
By a result of Katsura and Sch\"utt \cite{KS}, 
we may assume that $a_i = 1$ and $b_i = 2$ for all $i = 1, 2, \ldots, 6$.
Thus, we may assume that there is ${\mathcal L} \in {\rm Pic} (X)$ such that
$$
     3{\mathcal L} = \sum_{i=1}^{6} (C_i + 2C'_i).
$$
Note that $F\cdot {\mathcal L} = 0$. A direct computation gives
\begin{equation}\label{L^2}
    {\mathcal L}\cdot {\mathcal L}= -4.
\end{equation}

\begin{lemma}\label{order 3}
The invertible sheaf ${\mathcal O}_F({\mathcal L})$ has order $3$ in ${\rm Pic}^0(F)$.
\end{lemma}

\begin{proof}
Consider the following exact sequence:
$$
0 \longrightarrow  {\mathcal O}_X({\mathcal L}-F) \longrightarrow {\mathcal O}_X({\mathcal L})
 \longrightarrow {\mathcal O}_F({\mathcal L}) \longrightarrow 0.
$$
The associated long exact sequence in cohomology starts with
$$
\begin{array}{c}
0 \longrightarrow {\rm H}^0(X, {\mathcal O}_X({\mathcal L}-F)) \longrightarrow {\rm H}^0(X,{\mathcal L}) 
\longrightarrow {\rm H}^0(F,{\mathcal O}_F({\mathcal L})) \\
\longrightarrow {\rm H}^1(X, {\mathcal O}_X({\mathcal L}-F)).
\end{array}
$$
We know that ${\rm H}^0(X,{\mathcal L}) = 0$, since $\mathcal L$ obviously is not effective.
Hence  also ${\rm H}^0(X, {\mathcal O}_X({\mathcal L}-F))=0$.
Suppose that $\dim {\rm H}^2(X, {\mathcal O}_X({\mathcal L}-F)) \neq 0$. 
By Serre duality, this implies that
$\dim {\rm H}^0(X, {\mathcal O}_X(F - {\mathcal L}))\neq 0$.
Let $h$ be a nonzero element of ${\rm H}^0(X, {\mathcal O}_X(F - {\mathcal L}))$. 
$$
\begin{array}{l}
 h^3 \in {\rm H}^0(X, {\mathcal O}_X(3F - 3{\mathcal L}))  \\
 \cong {\rm H}^0(X, {\mathcal O}_X(3F - \sum_{i=1}^{6} (C_i + 2C'_i)))
 \subset {\rm H}^0(X, {\mathcal O}_X(3F)).
\end{array}
$$
Put $\varphi (F) = Q$. 
Since
$$
\varphi_{*}({\mathcal O}_X(3F)) \cong \varphi_{*}(\varphi^*({\mathcal O}_{{\mathbf P}^1}(3Q))) 
\cong \varphi_{*}({\mathcal O}_X)\otimes{\mathcal O}_{{\mathbf P}^1}(3Q)
\cong {\mathcal O}_{{\mathbf P}^1}(3Q),
$$
$h^3$ is a pullback of a rational function on 
${\mathbb P}^1$ having six zeros and
a pole of order less than four at the point $Q$. This is impossible.

More generally, one can show:

\begin{lemma}
For any $n\in\mathbb Z$ and $\epsilon\in \{\pm 1, \pm 2\}$,
we have ${\rm H}^0(nF+\epsilon \mathcal L)=0$.
\end{lemma}

\begin{proof}
We only study the case relevant to the previous argument.
All other cases can be proved along analogous lines.

Assume that $D=nF-\mathcal L\geq 0$.
Fix $i$ and write a fibre as $C_i+C_i'+C_i''$.
Then $D.F=0$ implies $D.C_i''=-1$. Hence $C_i''\subseteq{\rm supp}(D)$,
so $D'=D-C_i''\geq 0$.
But now $D'.C_i=-1$, so $D'-C_i\geq 0$,
and $(D'-C_i).C_i'=-1$ lets us continue the argument ad infinitum.
\end{proof}

With  ${\rm H}^0(X, {\mathcal O}_X(F - {\mathcal L})) = 0$,
the Riemann-Roch theorem and (\ref{L^2}) give
$$
- \dim {\rm H}^1(X, {\mathcal O}_X({\mathcal L}-F))
= \chi ({\mathcal O}_X({\mathcal L}-F)) = \frac{{\mathcal L}^2}{2} + 2 = 0.
$$
It follows from the long exact cohomology sequence that ${\rm H}^0(F, {\mathcal O}_F({\mathcal L}))=0$. In particular,
${\mathcal O}_F({\mathcal L})$ is a nontrivial invertible sheaf.

Since ${\mathcal L}^{\otimes 3} \sim \sum_{i=1}^{6} (C_i + 2C'_i))$, the restriction
${\mathcal O}_F({\mathcal L}^{\otimes 3})$ is trivial on $F$. Therefore,
${\mathcal O}_F({\mathcal L})$ is a nontrivial invertible sheaf of degree zero on $F$ 
whose third tensor power is trivial. Hence, it has order $3$ in ${\rm Pic}^0(F)$.
\end{proof}

We have an elliptic fibration $\varphi : X \longrightarrow {\mathbb P}^1$.
Let $X_{\eta}$ denote its generic fiber, and let ${\mathcal L}_{\eta}$ denote
the restriction of ${\mathcal L}$ to $X_{\eta}$. 

\begin{corollary}\label{cor:L_eta}
The invertible sheaf ${\mathcal L}_{\eta}$ has order 3 in ${\rm Pic}^0(X_{\eta})$.
\end{corollary}

\begin{proof}
Since the restriction of ${\mathcal L}$ to the fiber $F$ 
is ${\mathcal O}_F({\mathcal L})$, which is non-trivial,
${\mathcal L}_{\eta}$ is also non-trivial.
Let $U \subset {\mathbb P}^1$ be an open subset such that 
$\varphi^{-1}(U) \cap \sum_{i=1}^{6}(C_i + 2C'_i) = \emptyset$.
Then, ${\mathcal L}^{\otimes 3}$ is trivial over $\varphi^{-1}(U)$. 
In particular, its restriction to the generic fiber is trivial.
Thus, ${\mathcal L}_{\eta}^{\otimes 3}$ is trivial.
Consequently, ${\mathcal L}_{\eta}$ has order $3$.
\end {proof}

\begin{corollary}
The generic fiber $X_{\eta}$ is an ordinary elliptic curve.
\end{corollary}

\begin{proof}
Since ${\mathcal L}_{\eta} \in {\rm Pic}^0(X_{\eta})$ is a nontrivial invertible sheaf of order 3,
${\rm Pic}^0(X_{\eta})$ is an ordinary elliptic curve. Therefore, $X_{\eta}$ is also ordinary.
\end{proof}

\begin{remark}
The 3-divisible $A_2^{\otimes 6}$ configurations central to this section's arguments
cannot occur on supersingular K3 surfaces with Artin invariant $\sigma>7$ by \cite[Thm 1.1 (i)]{KS}.
\end{remark}

\section{Triple covering}\label{triple}
\label{s:3}

Let $\{U_i = {\rm Spec}(A_i)\}$ be an affine open covering of $X$, 
and let $\{f_{ij}\}$ be a cocycle with respect to the covering $\{U_i\}$
that defines ${\mathcal L}$. Let $f_i =0$ be a local equation for 
the effective divisor $\sum_{i=1}^{n}(C_i + 2C'_i)$ on $U_i$. 
After suitably adjusting the local equations $f_i$, we may assume as in \cite{KS} that
\begin{equation}\label{1}
       f_{ij}^3 = f_i/f_j \quad \mbox{on}~U_i\cap U_j.
\end{equation}
Let $\tilde{U}_i \longrightarrow U_i$ be the covering defined by
\begin{equation}\label{2}
     z_i^3 = f_i.
\end{equation}
Gluing these local coverings via the transition functions
$$
       z_i = f_{ij}z_j,
$$
we obtain a purely inseparable covering of degree 3:
$$
    f :  \tilde{X} \longrightarrow X,
$$
where $\tilde{X}$ is projective but may be singular. 

By Lemma \ref{order 3} the composite morphism 
$\varphi \circ f : \tilde{X} \longrightarrow {\mathbb P}^1$
is a (possibly singular) elliptic surface.
We denote its generic fiber by $\tilde{X}_{\eta}$.
The morphism $f$ induces a morphism 
$$
     f_{\eta} : \tilde{X}_{\eta} \longrightarrow X_{\eta}.
$$
Dually, we have a morphism between the relative Jacobians:
$$
   {}^{t}f : J(X) \longrightarrow J(\tilde{X}),
$$
which induces a morphism on the generic fibers:
$$
{}^{t}f_{\eta} : {\rm Pic}^0(X_{\eta}) \longrightarrow {\rm Pic}^0(\tilde{X}_{\eta}).
$$
Since $f_{\eta}$ is a purely inseparable morphism of degree 3 and $X_{\eta}$ is
an ordinary elliptic curve,
$f_{\eta}$ is the quotient by the group scheme $\mu_3$.
Consequently, the dual morphism ${}^{t}f_{\eta}$ is the quotient by the subgroup 
of 3-torsion points; by Corollary \ref{cor:L_eta}, this equals $\langle {\mathcal L}_{\eta} \rangle$.
Let $s$ be the section of $J(X) \longrightarrow {\mathbb P}^1$ corresponding to  
${\mathcal L}_{\eta} \in {\rm Pic}^0(X_{\eta})$ and denote by $\tau_s$ the automorphism of $J(X)$ given fibrewise
by translation by $s$. Then, by the above argument, 
the morphism ${}^{t}f$ corresponds to the quotient of $J(X)$ by the subgroup $\langle \tau_s \rangle$.
In particular, $J(\tilde{X})$ is birationally equivalent to $J(X)/\langle \tau_s \rangle$.

\section{The structure of relative Jacobian surface}
\label{s:Jac}

In this section, we first prove the following proposition.

\begin{proposition}\label{rational}
$J(X)/\langle s \rangle$ and $J(\tilde{X})$ are rational surfaces.
\end{proposition}

\begin{lemma}\label{K3}
$J(X)$ is a K3 surface. Moreover, it is supersingular.
\end{lemma}

\begin{proof}
The elliptic fibration $J(X) \longrightarrow {\mathbb P}^1$ is formally
isomorphic to the elliptic fibration $X \longrightarrow {\mathbb P}^1$.
By comparing their discriminants, we see that $J(X)$ is a K3 surface.
By Bombieri-Mumford \cite[Proposition 13]{BM}, we have
$b_2(X) -\rho (X) = b_2(J(X)) -\rho (J(X))$. Since $X$ is supersingular,
we have $b_2(X) -\rho (X)=0$. Therefore, $\rho (J(X))= b_2(J(X))$.
\end{proof}

The following theorem is due to Ito-Liedtke \cite[Introduction]{IL}.
\begin{theorem}
Let $X \longrightarrow {\mathbb P}^1$ be an elliptic K3 surface in characteristic $p>0$ 
with $p^n$-torsion sections $p^n\geq 3$. Then the following are equivalent:
\begin{itemize}
\item[$(1)$] The elliptic  fibration arises as Frobenius pullback from a rational elliptic fibration.
\item[$(2)$] $X$ is unirational.
\item[$(3)$] $X$ is supersingular.
\item[$(4)$] The fibration has precisely one additive fiber.
\end{itemize}
\end{theorem}

Since $J(X)$ is a supersingular K3 surface and  ${}^t\varphi : J(X) \longrightarrow {\mathbb P}^1$ 
has a $p$-torsion section $s$, it follows that the fibration has precisely one additive fiber.
Since the types of singular fibers of ${}^t\varphi : J(X) \longrightarrow {\mathbb P}^1$ 
coincide with those of $\varphi : X \longrightarrow {\mathbb P}^1$,
the possible configurations of singular fibers of ${}^t\varphi$ are as follows:
\begin{itemize}
\item[$({\rm i})$] Six ${\rm I}_3$ fibers, one ${\rm II}$ fiber and some ${\rm I}_1$ fibers,
\item[$({\rm ii})$] Five ${\rm I}_3$ fibers, one ${\rm IV}$ fiber and some ${\rm I}_1$ fibers.
\end{itemize}
Therefore, by the classification given in Ito-Liedtke \cite[Theorem 4.10]{IL}, 
we obtain the following two possiblities.

Case $({\rm i})$ Six ${\rm I}_3$ fibers and one ${\rm II}_4$ fiber,

Case $({\rm ii})$ Five ${\rm I}_3$ fibers and one ${\rm IV}_5$ fiber.

\noindent
Here, the subscripts in ${\rm II}_4$ and ${\rm IV}_5$ denote the Swan conductors $\delta$.

\subsection*{Proof of Proposition \ref{rational}}
Since $J(X)/\langle s \rangle$ is birationally equivalent to $J(\tilde{X})$,
it suffices to show that $J(X)/\langle s \rangle$ is rational.
The action of $s$ on the fibers of ${}^t\varphi : J(X) \longrightarrow {\mathbb P}^1$
is described by Ito-Liedtke \cite[Proposition 2.1]{IL}.
If one of the fibers is a supersingular elliptic curve, then that fiber is fixed by $s$.
In this case, it follows from Dolgachev-Keum \cite[Theorem 3.7]{DK} 
that $J(X)/\langle s \rangle$ is rational.
Thus, we may assume that none of the fibers is a supersingular elliptic curve.

Under the quotient by $s$, ordinary elliptic fibers are mapped to ordinary elliptic fibers, and
the singular fibers of type ${\rm I}_3$ are mapped to singular fibers of type ${\rm I}_1$.
The additive fiber is mapped to an additive fiber.
Hence, after resolving the singularities of $J(X)/\langle s \rangle$,
the singular fibers of the resulting elliptic fibration $J(\tilde{X}) \longrightarrow {\mathbb P}^1$
are of the following types:

Case $({\rm i})$ Six fibers of type ${\rm I}_1$ and one additive fiber,

Case $({\rm ii})$ Five fibers of type ${\rm I}_1$ and one additive type.

\noindent
Let $P$ be the point of ${\mathbb P}^1$ over which the additive fiber lies.
We denote by $m_P$ the number of irreducible components of the singular fiber over $P$
and by $f_P$ its conductor. We have the following formula:
\begin{equation}\label{f_P}
   f_P = {\rm ord}_{\rm P} \Delta_{\rm min} + 1 -m_P =
   \begin{cases}
   1 & \text{ at a multiplicative fibre},\\
   2 +\delta & \text{ at an additive fibre}.
   \end{cases}
\end{equation}
Here, $\Delta_{\rm min}$ denotes the minimal discriminant of the elliptic surface
$J(\tilde{X}) \longrightarrow {\mathbb P}^1$, obtained by resolving the singularities
of $J(X)/\langle s \rangle \longrightarrow {\mathbb P}^1$,
and $\delta$ denotes the Swan conductor.
Since the conductor is invariant under isogeny,
we can calculate $f_P$ using
the elliptic fibration $J(X)\longrightarrow {\mathbb P}^1$.
More precisely, if the additive fiber is of type ${\rm II}$ 
or ${\rm IV}$, we have $f_P = 6$
in Case (i)  and $f_P = 7$ in Case (ii), respectively.
Here, the subscripts in ${\rm II}_4$ 
and ${\rm IV}_5$ indicate the Swan conductors, as before.

Now, suppose that $J(X)/\langle s \rangle$, equivalently $J(\tilde{X})$, is a K3 surface. 
Then, we have
$$
    24 = c_2(J(\tilde{X})) = \sum_{Q \in {\mathbb P}^1} {\rm ord}_{Q} \Delta_{\rm mini}.
$$
For a singular fiber of type ${\rm I}_1$, the order of the minimal discriminant is 
equal to $1$.
Therefore, we obtain

Case $({\rm i})$ $6 + {\rm ord}_P \Delta_{\rm mini} = 24$,

Case $({\rm ii})$] $5 + {\rm ord}_P \Delta_{\rm mini} = 24$.

\noindent
It follows from (\ref{f_P}) that $m_P= 13$ in both cases.
The only possible additive fiber with $13$ irreducible components
is type ${\rm I}_8^{*}$. However, the conductor of a singular fiber 
of type ${\rm I}_8^{*}$ is 2 (Miyamoto-Top \cite[Theorem 2.1 (a)]{MT}, 
which contradicts the fact that $f_P= 6$ or $7$.
Hence, $J(X)/\langle s \rangle$ is not a K3 surface.
Since $J(X)$ is a K3 surface by Lemma \ref{K3}, we have the Kodaira dimension
$\kappa(J(X))=0$ and the irregularity $q(J(X)) = 0$.
Since ${}^t\varphi$ is a separable morphism, it follows that $\kappa(J(\tilde{X})) \leq 0$ 
and $q(J(\tilde{X}))= 0$. 
Moreover, since the elliptic fibration $J(\tilde{X}) \longrightarrow {\mathbb P}^1$
has a section, $J(\tilde{X})$ cannot be an Enriques surface. Therefore,
we must have $\kappa(J(\tilde{X})) = -\infty$, and hence 
$J(X)/\langle s \rangle$ is rational.
This completes the proof of Proposition \ref{rational}.
\qed

\begin{theorem}[Theorem \ref{thm}]
Let $X$ be a supersingular K3 surface in characteristic 3 with Artin invariant $\sigma = 7$.
Then, $X$ is unirational. Moreover, $X$ is a Zariski surface.
\end{theorem}

\begin{proof}
By Katsura-Sch\"utt \cite[Thm.\ 1.1 (ii)]{KS}, $\tilde{X}$ is either K3 or rational.
On the other hand, $J(\tilde{X})$ is a rational surface by Proposition \ref{rational}. Therefore, by Lemma \ref{K3}
$\tilde{X}$ is not a K3 surface. Hence, $\tilde{X}$ is a rational surface.
Since $f : \tilde{X} \longrightarrow X$ is a purely inseparable morphism of degree 3,
it follows that $X$ is a Zariski surface.
\end{proof}

\section{Kondo's elliptic K3 surfaces as Zariski surfaces}\label{sec:kondo}

We first recall some examples given by Kondo \cite[\S7]{Ko}. 
For each prime $m$ in Table~\ref{tab:kondo}, he gave a complex elliptic K3 surface with a non-symplectic automorphism of order $m$, namely in terms of a minimal Weierstrass form
\begin{equation}\label{eq:S}
y^2=x^3+t^ax+t^b
\end{equation}
with $(a,b)$ as in the table. Note that $m=|3a-2b|$.

\begin{table}[h]
\[
\begin{array}{c|c|c|c}
m&(a,b)&\text{fibre at }t=0&\text{fibre at }t=\infty\\\hline
19&(7,1)&\II&\III\\
17&(7,2)&\IV&\III\\
13&(5,1)&\II&\III^*\\
11&(5,2)&\IV&\III^*\\
9 & (5,3) & \I_0^* & \III^*
\\
7&(3,8)&\III^*&\IV^*\\
5&(3,7)&\III^*&\II^*
\end{array}
\]
\caption{Kondo's elliptic K3 surfaces \cite[\S7]{Ko}}\label{tab:kondo}
\end{table}
In fact, only the surface with m = 9 is not treated in [10, \S 7], although the argument in this section applies similarly.

In this section we study the K3 surfaces defined by the same equations in characteristic $p$. Let $k$ be an algebraically closed field of characteristic $p\ne2$, and let $S_m$ be the Kodaira--N\'eron model over $\PP^1_t$ of \eqref{eq:S} over $k$. 
Denote Euler's totient function by $\phi$.
Our result is the following.

\begin{theorem}\label{thm:kondo}
Let $m\in\{19,17,13,11,9,7,5\}$, and suppose that $p$ is congruent modulo $m$ to one of the two residues in the following table.
\[
\begin{array}{c|ccccccc}
m&19&17&13&11&9&7&5\\\hline
p\bmod m&2,\,10&3,\,6&2,\,7&2,\,6&
2,\,5 &
3,\,5&2,\,3\\
\sz(S_m)&9&8&6&5&3&3&2
\end{array}
\]
Then $S_m$ is a supersingular K3 surface with Artin invariant $\sz(S_m)=\phi(m)/2$ as in the table, and it is a Zariski surface.
\end{theorem}

\begin{remark}
The cases $m=5, 7$ were already analyzed in \cite{KS}.
Our argument extends the methods developed there.
\end{remark}

\begin{proof}
Write $S=S_m$ and $d=3a-2b=\pm m$, and let $\zeta\in k$ be a primitive $m$-th root of unity. Put $j=3$ if $m\in\{17,7\}$, and $j=2$ if $m\in\{19,13,11,9,5\}$. Then the assumption on $p$ says that $p\equiv j$ or $pj\equiv1\pmod m$.

Checking that $S$ is a K3 surface is easy, for instance using good reduction or the general degree criterion for minimal Weierstrass forms from  \cite{SS}.
Note that the regular $2$-form is $\omega=dx\wedge dt/y$.

For later use, we write $k(S)$ as a cyclic extension of a rational function field in two variables. Put $U=t^{a-b}x$, and $V=t^{3(a-b)/2}y$ if $b$ is odd, $V=t^{-b/2}y$ if $b$ is even. Then \eqref{eq:S} becomes $V^2=U^3+t^{d}(U+1)$ if $b$ is odd, and $V^2=U+1+t^{-d}U^3$ if $b$ is even. Hence $k(S)=k(U,V,t)$ with
\begin{equation}\label{eq:plane}
t^{d}=G:=
\begin{cases}
(V^2-U^3)/(U+1)&\text{if } m\in\{19,13,9,5\},\\[0.5ex]
U^3/(V^2-U-1)&\text{if } m\in\{17,11,7\}.
\end{cases}
\end{equation}

Next we show that $S$ is a Zariski surface by the method of 
\cite[\S4]{KS20},
but allowing for more shapes of curves. 
If we let $C$ be the smooth projective model of 
\begin{eqnarray}
\label{eq:C}
y_0^{m}=h(x_0) \;\;\; \text{ with } \;\;\; h(x_0)=x_0(x_0-1)^j,
\end{eqnarray}
 then $\tau(x_0,y_0)=(x_0,\zeta y_0)$ acts as an automorphism of order $m$ on $C$. Put
\[
Y_n=(C\times C)/\langle\tau\times\tau^n\rangle\qquad(m\nmid n).
\]
With coordinates $(x_1,y_1)$ and $(x_2,y_2)$ on the two factors, the invariant $z=y_2/y_1^n$ gives
\[
k(Y_n)=k(x_1,x_2,z),\qquad z^{m}=F_n:=h(x_2)/h(x_1)^n .
\]

\begin{claim}
The surface $Y_1$ is rational. 
\end{claim}

\begin{proof}
Indeed, with $w=(x_1-1)/(x_2-1)$ the relation becomes $z^{m}w^jx_1=x_2$. Since $x_1=1+w(x_2-1)$, this is linear in $x_2$, so $k(Y_1)=k(w,z)$.
\end{proof}

\begin{claim}
There is a purely inseparable map $Y_1\dashrightarrow Y_j$ of degree $p$. 
\end{claim}

\begin{proof}
Since $h\in\F_p[x_0]$, the map $\phi(x_0,y_0)=(x_0^p,y_0^p)$ is a $k$-morphism $C\to C$ of degree $p$ with $\phi\circ\tau=\tau^p\circ\phi$. 
So $\mathrm{id}\times\phi$ induces a dominant map $Y_1\dashrightarrow Y_p$ of degree $p$, namely $(x_1,x_2,z)\mapsto(x_1,x_2^p,z^p)$. 
It is purely inseparable, since its image field contains $k(Y_1)^p=k(w^p,z^p)$. Moreover 
$$Y_p\cong Y_j.
$$ 
Indeed, either $p\equiv j\pmod m$ and we are done, 
or $pj\equiv1\pmod m$; in the second case, after exchanging the factors, $\langle\tau^p\times\tau\rangle=\langle\tau\times\tau^j\rangle$, because $(\tau^p\times\tau)^j=\tau\times\tau^j$.
\end{proof}

Up to piecing everything together, it remains to show the following:

\begin{claim}
$Y_j$ is birational to $S$. 
\end{claim}

\begin{proof}
Put $K=k(x_1,x_2)$, so that $k(Y_j)=K(F_j^{1/m})$. Note that $K(G^{1/m})=K(F_j^{1/m})$ whenever $G=\gamma F_j^r\lambda^m$ with $\gamma\in k^\times$, $\lambda\in K^\times$ and $r$ prime to $m$. So by \eqref{eq:plane} it suffices to find $U,V\in K$ with $K=k(U,V)$ for which $G$ has this form.

Let $m\in\{19,13,9,5\}$, so $j=2$. Choose $i\in k$ with $i^2=-1$ and put
\[
U=\frac{x_2-1}{(x_1-1)^2},\qquad V=\frac{i\,(x_1-x_2)}{x_1(x_1-1)}\,U .
\]
Then $x_1=U(U+1)/(U^2-iV)$ and $x_2=1+U(x_1-1)^2$, so $K=k(U,V)$. With $\eta=(x_1-1)^2+x_2-1$ we have $V^2-U^3=-x_2\,\eta\,U^2/(x_1^2(x_1-1)^2)$ and $U+1=\eta/(x_1-1)^2$, so
\[
G=-\frac{x_2(x_2-1)^2}{x_1^2(x_1-1)^4}=-F_2 .
\]

Let $m\in\{17,11,7\}$. Put $\eta=(1-V)/2$ and $\xi=U/(2(V-1))$, so that $U=-4\eta\xi$, $V=1-2\eta$ and $V^2-U-1=-4\eta(1-\eta-\xi)$. Thus $k(U,V)=k(\eta,\xi)$ and $G=16\eta^2\xi^3/(1-\eta-\xi)$. Now define $\eta,\xi\in K$ by
\[
(\eta,\xi)=
\begin{cases}
\Bigl(\dfrac{(x_1-1)(x_2-1)}{x_1x_2},\ \dfrac{x_2-1}{x_1x_2}\Bigr)&\text{if } m=17,\\[2.2ex]
\Bigl(-\dfrac{x_1}{x_2-1},\ \dfrac{x_1x_2}{x_2-1}\Bigr)&\text{if } m=11,\\[2.2ex]
\Bigl(\dfrac{x_1x_2}{x_1-1},\ -\dfrac{1}{x_1-1}\Bigr)&\text{if } m=7.
\end{cases}
\]
In each case $K=k(\eta,\xi)$: we have $(x_1,x_2)=(1+\eta/\xi,\,1/(1-\xi x_1))$, $(\eta+\xi,\,-\xi/\eta)$ and $(1-1/\xi,\,-\eta/(\xi x_1))$, respectively. Moreover $1-\eta-\xi$ equals $1/x_2$, $1-x_1$ and $x_1(1-x_2)/(x_1-1)$, respectively, so
\[
G=
\begin{cases}
\dfrac{16(x_1-1)^2(x_2-1)^5}{x_1^5x_2^4}=16\,F_3^{-4}\Bigl(\dfrac{x_2-1}{x_1(x_1-1)^2}\Bigr)^{17}&\text{if } m=17,\\[2.2ex]
-\dfrac{16\,x_1^5x_2^3}{(x_1-1)(x_2-1)^5}=-16\,F_2^{3}\Bigl(\dfrac{x_1(x_1-1)}{x_2-1}\Bigr)^{11}&\text{if } m=11,\\[2.2ex]
\dfrac{16\,x_1x_2^2}{(x_1-1)^4(x_2-1)}=16\,F_3^{2}\Bigl(\dfrac{x_1(x_1-1)^2}{x_2-1}\Bigr)^{7}&\text{if } m=7.
\end{cases}
\]
This proves the claim.
\end{proof}

In all seven cases $k(S)=K(G^{1/m})=K(F_j^{1/m})=k(Y_j)$. 
Consequently, the K3 surface $S$ is dominated by the rational surface $Y_1$ through a purely inseparable map of degree $p$, so it is a Zariski surface. 
In particular $S$ is unirational, hence supersingular \cite[Cor.~2]{Sh}.

Finally we determine the Artin invariant. Choose an integer $\ell$ with $6\ell\equiv b\pmod m$. 
Since $3a\equiv2b\equiv 12\ell \pmod m$, the map
\[
g(x,y,t)=(\zeta^{2\ell}x,\zeta^{3\ell}y,\zeta t)
\]
preserves \eqref{eq:S}. Since $S$ is the minimal model, $g$ induces an automorphism of $S$. It multiplies $\omega$ by $\zeta^{1-\ell}$, which is a primitive $m$-th root of unity;
for $m$ prime, this follows uniformly  because $b\not\equiv6\pmod m$;
for $m=9$, one can infer it directly from $\ell=2$.

By a theorem of Nygaard \cite[Thm.~2.1]{Ny}, every automorphism of a supersingular K3 surface in characteristic $p>2$ acts on the regular $2$-forms by a $(p^{\sz}+1)$-th root of unity (see also \cite[Thm.~2.4]{Ja}). 
Hence 
$$p^{\sz(S)}\equiv-1\pmod m.
$$ 
By choice, $j$ is a primitive root modulo $m$, hence so is $p$, and therefore 
\begin{eqnarray}
\label{eq:phi}
\sz(S)\equiv\phi(m)/2\pmod{\phi(m)}.
\end{eqnarray}
As $1\le\sz(S)\le10$ by \cite{Ar}, this gives $\sz(S)=\phi(m)/2=(m-1)/2$ if $m\ge11$.

Let $m=9, m=7$ or $m=5$. The zero section, a fibre and the components of the fibres of type $\III^*$ and $\II^*$ span a sublattice  
$L\subset\NS(S)$ isometric to $U\oplus E_7$, resp.\ $U\oplus E_7\oplus E_8$, of rank $9$ (for $m=9,7$), resp.\ $17$ (for $m=5$), 
and discriminant $\pm2$. 
As $p$ is odd, $L\otimes\Z_p$ is an orthogonal summand of $\NS(S)\otimes\Z_p$. 
Therefore the discriminant group $(\Z/p\Z)^{2\sz(S)}$ of $\NS(S)$ is generated by at most corank$(L)$ many elements, i.e.\ by
$22-9=13$ (for $m=9,7$), resp.\ $22-17=5$ (for $m=5$), elements. Thus $\sz(S)\le6$, resp.\ $\sz(S)\le2$, and again $\sz(S)=\phi(m)/2$
by \eqref{eq:phi}.
\end{proof}

\medskip
\noindent\textbf{Open problems.} Let $p$ be odd. 
The second and the third authors
asked whether every supersingular K3 surface is a Zariski surface \cite{KS20}; 
in characteristic $2$ this holds \cite{RS}. Every supersingular K3 surface $X$ 
with $\sz(X)\le9$ is unirational \cite{Zou}, so the question concerns the inseparable degree.

(1)
To our knowledge, no Zariski K3 surface with $\sz=10$ is known. 
A natural candidate is Kondo's double plane \cite[(7.12)]{Ko}
\[
S: \;\;\; w^2=x_0^6+x_0x_1^5+x_1x_2^5 .
\]
If $p$ is a primitive root modulo $25$, it is a supersingular K3 surface with $\sz=10$ \cite[\S5, Table~5.1]{Ja}. It is dominated by the Fermat surface of degree $50$, hence unirational \cite[Prop.~1]{Sh} (see also \cite[Ex.~5.9]{Zou} for $p=13$). 
Interestingly, $S$ is dominated by a mixed product $C_1 \times C_5$, with subscripts equalling $j$ from \eqref{eq:C}.
However, no quotient $(C_1\times C_5)/\langle\tau\times\tau^n\rangle$ turns out to be rational.
Hence the argument used above to derive the Zariski property does not seem to apply here.

(2)
The surface $S_{19}$ is dominated by the Fermat surface of degree $38$.
Hence it is unirational in characteristic $p=3$, 
because $3^9\equiv-1\pmod{38}$ (cf. \cite[Prop.~ 1]{Sh} and \cite[Thm.~ 4.3]{SK}). Since $3$ is a primitive root modulo $19$, the argument above gives $\sz(S_{19})=9$. But Theorem~\ref{thm:kondo} does not show that $S_{19}$ is a Zariski surface in characteristic $3$.

(3)
Is every supersingular K3 surface in characteristic $3$ with $\sz=8$ or $9$ a Zariski surface?

\section*{Statements and Declarations}

\subsection*{AI declaration}
During the preparation of this work, the first author utilized Claude (Anthropic) 
as an interactive assistant for exploring heuristics, brainstorming proof strategies, 
and refining the text. All mathematical assertions and formal proofs were carefully evaluated,
independently verified, and extensively reworked by the authors to ensure full mathematical rigor. 
The authors assume full responsibility for the correctness of all results and 
the final content of the manuscript.

\subsection*{Competing Interests.}
The authors declare that there are no competing interests.

\end{document}